# Distribution strategy and planning by optimising the algorithm to distribute relief items in disaster environments

Bhupesh Kumar Mishra[1], Samia Abid[1]

1: Centre of Excellence for Data Science, Artificial Intelligence and Modelling (DAIM), University of Hull, UK, 2

* Correspondence: bhupesh.mishra@hull.ac.uk

**Abstract:**

After a disaster, distributing relief items is required to minimise impact and improve survivors’ quality of life. An effective distribution strategy is essential to distribute relief items to all disaster-affected regions to achieve this. Feasible multiple distribution schedules are crucial to optimise the multiple objectives and constraints associated with the distribution task. Over the years, many distribution approaches have been used for relief item distribution in disaster environments. Maximising demand satisfaction, minimising travel distance, operational cost, and distribution time are among the major objectives in the relief-item distribution task. These objectives are often associated with their corresponding constraint sets, which make the distribution task even more challenging and complex. To meet these objectives under the given constraint set, the relief item distribution strategy requires operational planning to generate optimised relief item distribution schedules. However, algorithm-generated distribution schedules are not always feasible given vehicle availability at supply points and geographical transportation routes across regions. Therefore, these challenges lead to the need for an enhanced and optimised algorithm to distribute relief items. In this work, we propose a cluster-based nearest neighbour greedy search with a feasibility check (CnnGSF) algorithm for relief item distribution. The proposed algorithm considers vehicle and route feasibility, along with the vehicle’s transit delay, when generating relief distribution schedules. Minimisation of distribution time and operational cost are set as objectives, along with performance measures to evaluate the algorithm. The performance measures are analysed by applying the Chi-Chi earthquake use case geographical information, which has four supply points and twenty-nine disaster regions. The proposed algorithm is compared with the greedy-search-based multi-objective genetic algorithm (GSMOGA) for distributing relief item schedules in the same use case. The experimental analysis shows that the proposed algorithm minimises the distribution time, with a 44.44% improvement in the delay time, which improves the overall relief item distribution time. The overall improvement in distribution time for CnnGSF is 15.04% compared with GSMOGA.

## 1. Introduction

Disasters such as earthquakes, flooding, hurricanes, and others have affected the world, causing serious casualties to citizens [1, 2]. These disasters have also affected social, financial, ecological, and physical infrastructure in affected regions [3-5]. Relief Items Distribution (RID) is a major post-disaster relief management activity in any disaster environment. However, RID is a complex optimisation problem, characterised by irregular demands of relief items, constraints on time and available resources at different geographical locations [6]. Apart from these challenges, optimisation of vehicle selection and transportation routes is also crucial in generating effective distribution schedules [7]. The interrelationships among demand for relief items, disaster regions and supply points’ geographical locations, resource availability, and vehicle and transportation route selections make the distribution strategies complex [8-10]. In general, key challenges for RID are uncertainties regarding information, limited vehicle availability, efficient resource utilisation and timely distribution schedules [11]. Regardless of these challenges, any RID algorithm should reduce distribution time and unmet relief demand to make the distribution plan more responsive. In other words, disaster victims require quick access to relief items immediately after a disaster through an efficient relief-item distribution schedule to improve their quality of life [12-14]. For an optimal RID model, finalising the supply point for allocating resources and hence generating operative distribution schedules defines the responsiveness quality of the distribution schedule. This means that an optimised distribution schedule should minimise the response time of relief item distribution across all the disaster regions. Therefore, the RID task involves numerous activities such as route finding, vehicle assignment, and delivering relief items and other necessities to disaster regions. All these activities share the aim of helping disaster victims survive by delivering relief items as quickly as possible.

For any distribution model, precise decisions such as selecting vehicle routes, assigning supply points, and generating distribution schedules are required. [15]. To cover all these aspects, the distribution algorithms need to optimise the multi-objective RID model. For the effectiveness of any distribution algorithm, performance measures are often analysed to check the effectiveness of the distribution strategy. Distribution time, operational cost, and fair demand satisfaction are among the parameters that are commonly monitored and analysed during the decision-making process to check the effectiveness of the distribution algorithms. Mostly, the relief item distribution algorithms in disaster environments are mainly concerned with optimisation of distribution time, operational cost, unmet demand, early response, and resource allocation proportional to the victims. [16-18]. However, distribution strategies must manage multiple decisions on distribution flexibility for effective and efficient distribution management, as not all generated distribution schedules may be feasible given vehicle flexibility and the flexibility of geographical transportation routes. Applying feasibility analysis to the distribution schedule selects the vehicles that can optimise the use of vehicles’ capacity and hence select the more feasible transportation routes in terms of distribution time minimization and hence the associated cost. The flexibility analysis on distribution schedules also helps to explore the available relief items and vehicles at the supply points to make the distribution schedule more effective.

This paper presents an efficient relief items distribution algorithm to improve the performance of distribution time and cost along with operational feasibility. The proposed algorithm applies a cluster-based nearest neighbour heuristic greedy search with a feasibility check to optimise the relief items distribution strategy in disaster environments. This algorithm addressed the issue of transportation delay time as well as viable vehicle routes and relief item supply based on feasibility checks while generating relief item distribution schedules. The major contribution of this work is to present an improved relief item distribution algorithm that minimises distribution time and operational cost, along with more realistic feasible distribution strategies in terms of dispatching the vehicles with relief items from supply points to the disaster regions. Feasibility checks for vehicles and routes are implemented to avoid infeasible vehicle and route selections while generating the distribution schedules. The experimental results are compared with the greedy search-based multi-objective genetic algorithm (GSMOGA) used by Chang et. al [19]. The experimental results show improvements compared to GSMOGA in terms of minimisation of distribution time and hence the associated cost, which is a very crucial decision-making factor while generating relief item distribution schedules in disaster environments.

The rest of the paper is organised as follows: In Section 2, the related literature on this problem domain has been presented. Section 3 presents the proposed solution approach for the distribution task.

Section 4 describes the proposed CnnGSF. Section 5 presents experiments and a comparative analysis with GSMOGA. Finally, Section 6 presents the discussion and conclusions of this study.

## 2. Related Works

Over the years, researchers have used several diverse approaches to solve distribution scheduling problems. In general, those approaches have been classified under either mathematical or soft computing methods. [17, 20-22]. In mathematical and soft computing methods, selecting the supply point and vehicles for allocating relief items and generating effective distribution schedules are major concerns. Relief items can be distributed from a single supply point or multiple supply points. Lin et al. [23] In their distribution model, they assumed a single centralised supply point and multiple disaster regions dispersed geographically. In their model, they generated distribution schedules using a decomposition-and-assignment heuristic approach. In the extended model, they introduced temporary supply points in the disaster regions to improve distribution effectiveness. [24]. In this extended model, relief items were moved to the temporary supply points, and disaster regions received relief items from the corresponding assigned temporary supply points.

In addition to the single supply point approach, multiple supply points are another distribution approach, as shown in different models. [25-27] The distribution models considered multiple supply points for distributing relief items. To make the multiple supply point model more effective, one alternative is to decompose disaster regions and supply points into many small groups when assigning supply points. To create small, manageable groups, clustering has also been used to divide entire regions into small subgroups. Ozadmar and Demir [28] Used a hierarchical clustering and routing procedure that classified disaster regions into smaller cluster units by applying k-means heuristic partitioning, where each disaster region was disaggregated into its sub-network with many disaster regions within each cluster. Bard and Jarrah [29] Used a three-phase procedure for clustering with a large number of data points. They iteratively added disaster regions to the cluster until time or volume constraints were met. The generated clusters were nearly equal in size, making this approach an even load-distribution model. Shue[30] Applied a hybrid fuzzy approach for clustering disaster regions with the iterative assignment of disaster groups. The iterative assignment was based on the time difference in relief arrival to a given affected area, the casualty ratio, the proportion of the helpless group, and the significance of building damage conditions for the distribution task. In the enhancement of this work, a multi-criteria fuzzy clustering [31] technique was used to cluster disaster regions using dynamic relief-demand forecasting, affected-area grouping, and relief-demand urgency determination. The urgency of relief-item demand in terms of the composite weighted multi-objective optimisation model was applied for relief item distribution across different disaster-hit geographical regions. To manage network complexity, clustering has been combined with multi-point approaches. The authors in [32] used K-means clustering to group affected sites with open Tier-2 service centres; this approach produced distinct site assignments for each centre. In another study, researchers integrated K-means clustering with the set covering location problem, grouping affected areas by severity and geographic proximity to improve aid-post allocation over traditional district-based grouping [33]. Researchers in [34] applied K-means, DBSCAN, Gaussian mixture model, and Self-Organizing Maps to identify disasters by type and frequency. They used FEMA data to compare multiple clustering techniques and identify disaster patterns for response planning, which complements demand-point clustering for efficient resource allocation.

The literature and other research have also shown that heuristic approaches are among the most used methods for generating relief item distribution schedules with multiple objectives. Barreto et al. [35] applied an iterative heuristic algorithm for supply point searching and vehicle routing for the distribution, whereas Özdamar and Yi [36] used a heuristic approach for developing a path-builder to identify feasible and acceptable solutions. In similar work, Lin et al. [37] used two heuristic approaches to solve the distribution task in the disaster relief scenario. In their model, the first heuristic approach generated genetic algorithm-based tours, and the second assigned vehicles to split available vehicles to serve different geographical clusters. Chang et al. [19] applied a greedy-search-based multi-objective genetic algorithm for emergency logistics scheduling (GSMOGA), which integrates greedy search with a genetic algorithm. The model generated the optimal sequence for distributing available resources. The algorithm also adjusted distribution schedules from multiple supply points based on the requirements of disaster regions.

In recent years, several other heuristic approaches have been used for scheduling relief items. Nayeri et al. [38] used a heuristic-based approach for relief item distribution with the objective of minimising travel time, where they set up initial solutions with the heuristic method and then improved the solutions by using a genetic algorithm, particle swarm, and simulated annealing. Li and Yaping [39] applied only particle swarm optimisation for relief items scheduling with the optimization of the cost and time. Besides these, a hybrid of scheduling neighbourhood search and NSGA-II (NSGAII) algorithm has also been used for relief items scheduling with the objective of minimisation of time and cost, with a constraint of only one vehicle scheduled to travel from a supply point to a demand region.[40] . Beheshtinia and Fathi [41] used a meta-heuristic in combination with a mathematical mixed-integer linear programming model to schedule vehicles for relief item distribution. In their model, the minimisation of time has been set as an objective for vehicles to travel multiple demand regions with the option of getting relief items from multiple supply points. In a similar realm, Tarhan et al. [42] used a heuristic approach for relief item scheduling with multi-objective minimisation of time and unmet demand, along with path selection optimisation with tabu search that gives Pareto Optimal Solutions covering the entire Pareto frontier.

In general, relief item distribution tasks mostly cover multiple objectives to make the distribution task effective. [20, 43-45]. These objectives are mostly in terms of minimisation of unmet demand for relief items, distribution time, and operational costs of transportation. Vitoriano et al. [43-46] Applied a multi-criteria optimisation model for relief aid distribution problems to use in a decision support system. The model mainly focused on disaster response operations with time and cost constraints. Besides the minimisation of time and cost, Tzeng et al. [45] Used maximising satisfaction levels in their relief distribution model. Maximum utilisation of available resources at supply points was also among the objectives that had been achieved by using a two-phase greedy heuristic search [47], where disaster regions received relief items from the nearest corresponding supply point based on the availability of resources. The distribution plans were organised based on the information from supply points and disaster regions. The model used the genetic algorithm, where all disaster regions were used to encode chromosomes for searching the solution space. Individual chromosomes were changed into routing schedules applying a greedy-search-based strategy.

These existing models mainly focused on the minimisation of distribution time and fulfilment of the demand across the disaster regions. Most models considered multi-objective scenarios with three common objectives: travel time, cost, and resource demands. Distribution schedules generated by those models were mainly targeted at optimising those three objectives. However, factors such as delay time, feasibility of disaster regions’ demand, and vehicles’ routes also have a substantial impact on the performance of the relief distribution task in terms of minimising the relief items’ distribution time and associated costs. These parameters significantly affect total travel time, operational cost, effective utilisation of vehicles, route selection and disaster region demand fulfilment.

## 3. Relief Items Distribution Approach

Regardless of the need to optimise relief items distribution scheduling, there has been no single straightforward alternative approach that can solve the RID problem with all the given objectives and constraints set within a single model [48-50] [51]. Most of the distribution models are aimed at optimising time, cost, and minimising unsatisfied demand. Despite recent developments in relief item distribution algorithms for disaster scenarios, these algorithms still have limitations in transportation and route feasibility. In this work, we propose an efficient item distribution algorithm for disaster scenarios. This algorithm generates distribution schedules based on available information on disaster regions, relief resources at supply points, and available geographical transportation routes. This algorithm considers the minimisation of distribution time and operational costs, along with the minimisation of unmet demand, as objective functions, where the minimisation of distribution time and operational cost are directly proportional to the travel distance and delay in distribution. The algorithm also accounts for delay time when a vehicle must cover more than one disaster region. As an experimental case study, we applied the data used by Chang et al. [19]. The case study has data on disaster regions’ populations and available vehicle resources at supply points. Geographical latitude and longitude information for disaster regions and supply points was used to generate distances between any two points. A distance matrix (DM) stores the length of connecting routes from supply points to disaster regions. The Haversine formula [52] has been used to convert latitude and longitude values between two locations to obtain the connecting link’s length. Based on the link length, the DM contains the pairwise distance between points. The Floyd-Warshall algorithm was applied to generate the shortest distance between any two points in the relief task domain, as it performs better at finding all-pairs shortest paths in a dense graph [53]. The resulting matrix gives the minimum distance ($DM_{ij}$) between any two points i and j.

$$DM_{ij} = \begin{bmatrix} \text{dm11} & \cdots & \text{dm1j} \\ \vdots & \ddots & \vdots \\ \text{dmi1} & \cdots & \text{dmij} \end{bmatrix}$$

### 3.1. Objective Function

In this RID approach, minimisation of distribution time and minimisation of operational cost are set as two objective functions. These RIDs also incorporate the minimisation of unmet relief item demands across all disaster regions. The delay time also applies when a vehicle must transport relief items to more than one disaster region. A 30-minute delay is applied for unloading relief items, or any offset time at one demand region before the vehicle starts its journey to the next assigned demand region. This delay is applied as additional time at each intermediate demand region in the transportation routes. A set of variables, as listed in Table 1, is formulated to describe the RID problem as follows:

**Table 1.** Variables used in the model and their descriptions.

| Variables | Description |
| --- | --- |
| DR | Disaster Region |
| SP | Supply Point |
| Dc | Total demand for relief items in disaster regions |
| $V_t$ | Vehicle journey with multiple disaster regions. |
| $r_{ij}$ | Assigned DRs for $V_t$ with the $j^{th}$ journey to the $i^{th}$ vehicle. |
| $f\delta d(r_{ij})$ | A function that gives the partial relief items at $r_{ij}$ disaster regions. |
| $fdx, dy(r_{ij})$ | A function that returns the location of the $r_{ij}$ demand region |
| Nv | Number of vehicles assigned in relief items scheduling |
| $k_{max}$ | Maximum number of vehicle journeys planned in resource scheduling. |
| $jx_i$ | Executable missions of the assigned $i^{th}$ vehicle |
| $\Phi_i$ | The velocity of the $i^{th}$ vehicle |
| $\Psi_i$ | Cost of the $i^{th}$ vehicle |
| $T_{ij}$ | Time spent between disaster regions $r_{ij-1}$ and $r_{ij}$ of the $i^{th}$ vehicle |
| $T_{offset}$ | Offset time for the vehicle before starting the next journey. |
| DS | Distribution Schedule |
| RI | Relief Items |

Some symbols of variables, for example, $\Phi$, D, x in f(x) etc., are not defined. All variables should be defined.

### ***Minimisation of distribution time (f1)***

*i. Minimisation of distribution time (f1)*

$$\text{Min_}f_1(\text{DS}) = \sum_{i=1}^{Nv} \sum_{j=1}^{jxi} \text{kmax} + 30 * nV_t + T_{offset} + f(x) \tag{1}$$

$where \ 1 \leq jx_i \leq k_{max}$

Where $\text{kmax}$ is the total number of vehicle tours with multiple disaster regions and

$$f(x) = |x| = \begin{cases} \dfrac{\sum_{\alpha=1}^{j} D\left(\text{fdx,dy}(\text{ri},\alpha-1),\text{fdx,dy}(\text{ri},\alpha)\right)}{\Phi \text{i}} & , if \ \ \text{ri,j} - 1 \text{ and ri,j} \notin \text{Tij} \\ 0, \ if \ otherwise \end{cases} \tag{2}$$

Where f(x) is the additional time spent for the journey of partial demand of any vehicle, $\alpha$ denotes any partial scheduled journey assigned for the $i^{th}$ vehicle. Function $D(f_{dx,dy}(r_{i,\alpha-1}),f_{dx,dy}(r_{i\alpha}))$ defines the distance between $r_{i,\alpha-1}$ and $r_{i,\alpha}$ of the partial demand supply journey and $\Phi i$ is the velocity of the $i^{th}$ vehicle.

*ii. Minimisation of total vehicles’ operational cost (f2)*

$$\text{Min f2 (DS)} = \sum_{i=1}^{Nv} \Psi i \tag{3}$$

In this RID model, these two objectives are mainly focused on satisfying unmet relief item demand at each disaster, mathematically represented as:

$$\text{Min (DS)} = \text{Dc} - \left(\sum_{i=1}^{\text{Nv}} \sum_{j=1}^{\text{jxi}} f\delta d(r_{ij})\right), 1 \leq \text{jxi} \leq \text{kmax} \tag{4}$$

Five main constraints define these objectives: Supply point constraints: An $SP_i$ can supply relief items to one or more $DR_i$ only if RI and VI are available at that $SP_i$. An SPi can also supply RI to one or more $DR_i$. Disaster regions constraint: A $DR_i$ can receive RI only if it has RI demand and can receive RI from one or more $SP_i$. Relief items constraints: RI are supplied from $SP_i$ to $DR_i$ using assigned VI., Vehicle constraints: The vehicle must start its travel route from an $SP_i$ and end at an assigned $DR_i$ and can carry RI up to its maximum capacity. Location and transportation constraints: $DR_i$ must be connected directly or indirectly with one or more SPi by available transportation routes.

## 4. Cluster-based Nearest Neighbour Greedy search with Feasibility check (CnnGSF) Algorithm

This section describes the proposed Cluster-based Nearest Neighbour Greedy Search with Feasibility Check (CnnGSF) algorithm applied in the presented RID model. The CnnGSF algorithm is a hybrid approach that combines clustering, nearest-neighbour greedy search, and a feasibility check. First, the algorithm grouped the disaster regions into small sub-regions (clusters of demand regions) using the nearest-neighbour algorithm. The number of clusters equals the number of supply points. Within each sub-region, optimised distribution schedules have been generated by applying feasibility checks to remove infeasible distribution schedules. Figure 1 shows the general distribution flow using CnnGSF. From the figure, the algorithm first generates as many clusters as there are supply points using k-nearest neighbour clustering. Once clustering is complete (after several iterations), the algorithm generates distribution strategies for each cluster independently. A greedy heuristic search determines the distribution strategy for relief items within each cluster. The algorithm applies feasibility checks on vehicle demand and vehicle routes to obtain an optimal distribution strategy.

### *Feasibility Check:*

Feasibility checks prevent infeasible distribution schedules by ensuring vehicle and route feasibility. Delivering partial relief to a demand region using available free space in assigned vehicles may not reduce the total number of vehicle tours required to fulfil the relief demand in that disaster region. In such cases, assigning vehicles with partial relief to these disaster regions increases distribution time and operational cost. A vehicle feasibility check prevents infeasible vehicle tour selections. The vehicle feasibility check ensures that a vehicle is assigned to multiple disaster regions only if it meets the second disaster region’s demand. A route feasibility check prevents repeated travel routes. For example, in partial relief distribution from one demand region to the next, the sequence may use the route via the supply point. Because these partial-resource distribution routes reuse the same route, they increase travel distance and, therefore, travel time and cost. In this algorithm, the route feasibility check is applied to obtain optimal feasible vehicle routes that avoid any vehicle travelling the same route again.

### Greedy Heuristic Search:

A greedy heuristic search explores the optimal feasible solution with the given information. A greedy strategy may not find the best solution, but it can yield an optimal solution in a reasonable amount of search time. In this RID approach, a greedy heuristic search finds the optimal selection of the nearest feasible disaster region for distributing relief items from a supply point. The distance matrix and vehicle and route feasibility are used to identify the nearest feasible disaster region for distributing relief items from a supply point. Based on these components, the greedy heuristic search selects the optimal feasible disaster region for relief distribution from each supply point. In addition, if a vehicle has free space after allocating relief items, the greedy heuristic also finds the next nearest disaster region, with feasibility checks for the vehicle tour when vehicles carry relief items for more than one disaster region.

The greedy search generated relief-item schedules until all disaster regions were scheduled to receive items from their nearest supply points.

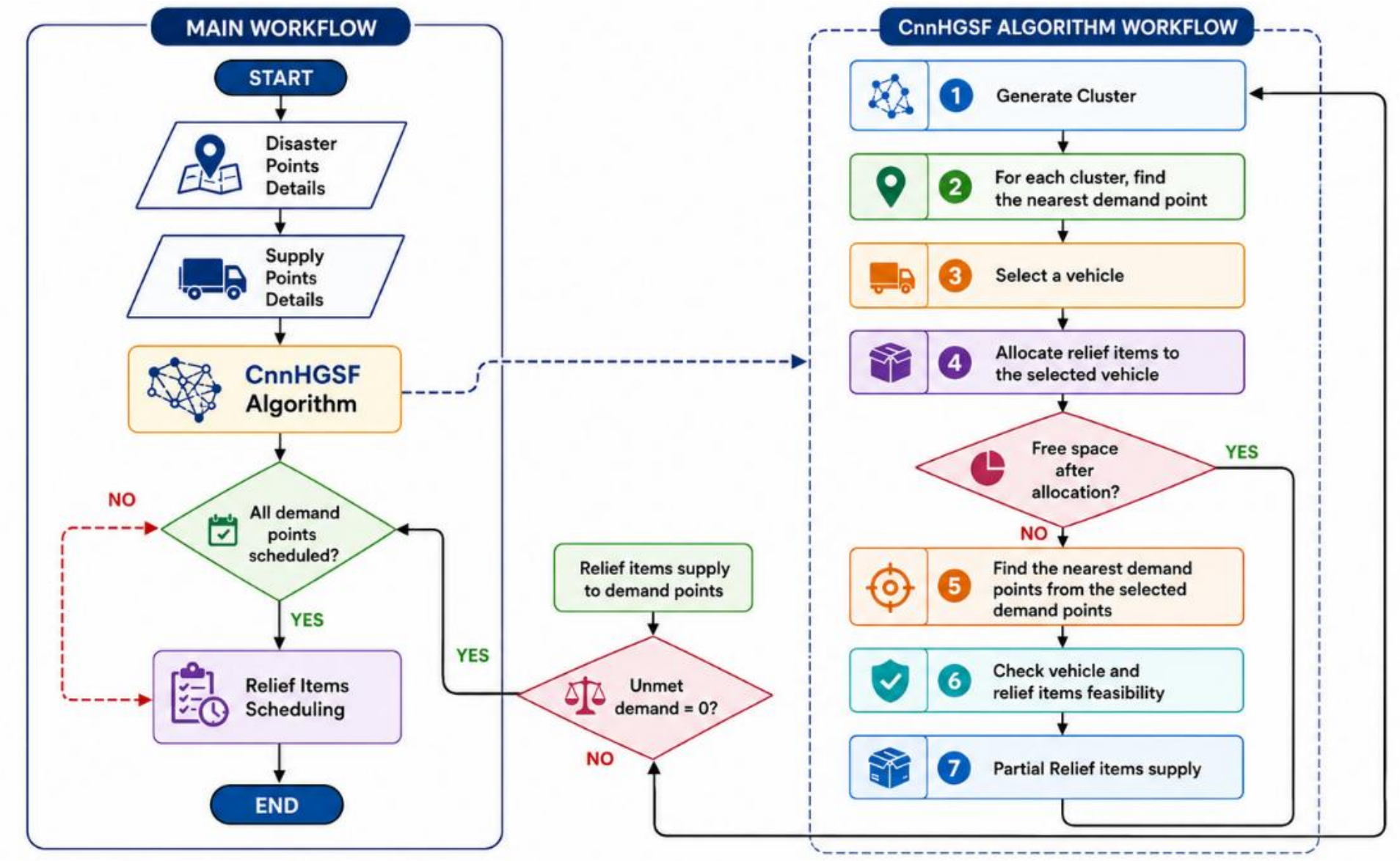

**Figure 1. Flowchart of the CnnGSF algorithm: Vehicle Selection**

In each cluster, the supply point searches for the nearest demand region within the cluster. More than one vehicle can be selected to carry relief items from supply points to a disaster region based on the demand region’s demand for relief items. If the demand of the selected disaster region is more than 90% of the loading capacity of the selected vehicle, the vehicle carries relief items to the assigned demand region only, whereas if the assigned vehicle has more than 10 % free space, a greedy search is applied to find the next nearest feasible disaster regions from the assigned demand region. The vehicle scheduling capacity is set to 90%, matching the selected comparative use case [19]. This is also aligned with the generalised optimal percentage of vehicle capacity, which is 90% of the full capacity [54]and can be used in RID modelling. Accordingly, in this work, any vehicle with less than 90% capacity is considered for carrying additional relief items to the next nearest feasible disaster regions. In other words, the vehicle uses its free space to carry relief items to the next nearest feasible demand region; i.e., the vehicle carries relief items for the assigned disaster region as well as to the next nearest feasible disaster region from the assigned disaster region, subject to feasibility checks. In this work, the use of available free space for the vehicles maximises the vehicle capacity utilization, which brings additional relief item distribution flexibility to the additional disaster regions as a partial distribution. This space utilisation approach can be applied to any distribution task where optimising vehicle space is intended to improve RID efficiency.

## 5. Computational Experiments, Result Analysis and Discussion

The simulation was performed on a machine with an Intel(R) Core(TM) i5-4590 CPU @3.30 GHz processor with 7.98 GB of RAM running on Windows 7 Enterprise. To validate the effectiveness and efficiency of the proposed CnnGSF algorithm, a case study from the Chi-Chi earthquake data is applied [7], considering the same geographical setup. The number of vehicles at supply points and their capacities are assumed (same as in the case study) as listed in Tables 2 and 3, respectively. Based on the disaster region's population, we calculated the number of victims for relief distribution. For distribution, the number of disaster victims in all twenty-nine disaster regions is set at 30% of the total population in that disaster region. The total number of relief items across all the disaster regions is calculated based on population as listed in Table 4. Also, 1 unit of relief item is assumed to be one pack containing food, water, and medicine, intended to support disaster victims’ survival and meet immediate needs just after the disaster. In addition, for distribution strategies, we assume 1 unit of relief item equals 1 kilogram of the vehicle’s loading capacity.

**Table 2.** Supply Point setting benchmarks (Chi-Chi earthquake), where S1:S4 are 4 supply points.

| Supply Points | S1 | S2 | S3 | S4 |
| --- | --- | --- | --- | --- |
| Number of Vehicles | 10 | 22 | 25 | 40 |

**Table 3.** Capacity of available vehicles

| Transportation Means | Loading capacity (Unit) | Speed (km/hr) |
| --- | --- | --- |
| Vehicle | 4000 | 40 |

**Table 4.** Relief items demand status of disaster regions

| Disaster region | Demand (units) | Disaster region | Demand (units) | Disaster region | Demand (units) |
| --- | --- | --- | --- | --- | --- |
| 1 | 6,500 | 11 | 3,900 | 21 | 5,200 |
| 2 | 4,000 | 12 | 9,800 | 22 | 8,500 |
| 3 | 6,500 | 13 | 6,500 | 23 | 4,200 |
| 4 | 3,800 | 14 | 4,700 | 24 | 8,300 |
| 5 | 3,900 | 15 | 7,000 | 25 | 6,500 |
| 6 | 9,800 | 16 | 4,800 | 26 | 4,800 |
| 7 | 6,500 | 17 | 4,300 | 27 | 4,700 |
| 8 | 4,000 | 18 | 8,800 | 28 | 10,800 |
| 9 | 6,500 | 19 | 7,000 | 29 | 6,200 |
| 10 | 3,800 | 20 | 3,800 | - | - |

Table 5 illustrates an example of distributing the relief items from a supply point to the disaster regions within the cluster. The distribution sequence in this example is for a single cluster zone, CLi, consisting of one supply point and several disaster regions. The supply sequence of disaster regions is generated based on the nearest-first to the supply point. Dp1(2+0) is the first demand region in the sequence; it reflects the nearest demand region from the supply point (Si). Similarly, Dp8, Dp4, Dp5 and Dp7 are the sequence of the disaster regions to be supplied with relief items from supply points (Si) based on the nearest demand region first. Superscript (2+0) of Dp1(2+0) reflects that two vehicles have been dispatched with a full load, and no vehicle has been assigned for partial distribution. Superscript (3+1*) of Dp4(3+1*) shows that three vehicles carry relief items only for the demand region Dp4, and one vehicle carries relief items for Dp4 and partial relief items for the next nearest feasible demand region from Dp4. In this case, Dp5 is the nearest feasible (resource feasible, vehicle feasible and route feasible) demand region from the demand region Dp4. Similarly, Dp5(1*+1) reflects that Dp5 receives one partial relief from one vehicle and then dedicates one vehicle to full-capacity relief items. Similarly, Dp7(2) reflects that two vehicles have been assigned for the distribution, and there is no partial relief distribution associated with this demand region.

Table 5: An example sequence of the relief items distribution schedule

| **Cluster** | **Supply Point** | **Supply Sequence** |
|---|---|---|
| CLi | Si | Dp1(2+0), Dp8(2+0),Dp4(3+1*), Dp5(1*+1), Dp7(2) |

The CnnGSF algorithm first generates four clusters, considering each supply point as a cluster centre. By iteratively applying nearest-neighbour classification based on the distance matrix, each disaster region is assigned to one of the clusters. The clusters with corresponding disaster regions are listed in Table 6. The distribution performance measures have been compared with the GSMOGA algorithm which has been applied to the same case study data for relief items distribution, as listed in Table 7. The comparison analysis showed that the GSMOGA generates eighteen partial distribution schedules with vehicle transit at the intermediate disaster regions whereas the CnnGSF generates only eight partial distribution schedules. Fewer partial distributions improve overall travel time, as fewer delays appear in the distribution schedules. The CnnGSF algorithm shows a 44.44% improvement in the delay time when the delay time is also considered. Delay time also affects overall distribution time. The CnnGSF algorithm improves the overall distribution time by 15.04% compared with the GDMOGA algorithm. In emergency scenarios, early distribution of relief items to disaster regions is crucial, and this improvement in distribution time underscores the importance of the proposed algorithm.

The results, as plotted in Figure 3 (a,b,c,d), also show that the CnnGSF algorithm has a lower total travel distance and, therefore, lower total travel time and cost than GSMOGA. In GSMOGA, the evolutionary search may assign a disaster region to a farther supply point; however, CnnGSF always assigns the nearest supply point to distribute relief items to a disaster region. That is, the proposed approach guarantees selecting the nearest supply point for the relief item distribution task (which is crucial in a disaster environment). Under the same scenario, the CnnGSF algorithm achieves 4.38% less total travel distance for vehicles traveling from all supply to demand nodes than GSMOGA.

**Table 6.** Cluster with supply point and nearest demand region supply sequence in each cluster.

| **Cluster** | **Supply Point** | **Supply Sequence (Disaster Regions)** |
|---|---|---|
| Cl1 | Sp1 | Dp8,Dp9,Dp10,Dp11,Dp12 |
| Cl2 | Sp2 | Dp5,Dp4,Dp3,Dp6,Dp2,Dp7,Dp1 |
| Cl3 | Sp3 | Dp13,Dp14,Dp15,Dp16,Dp17 |
| Cl4 | Sp4 | Dp23,Dp22,Dp20,Dp21,Dp24,Dp25,Dp19,Dp18,Dp26,Dp27,Dp28,Dp29 |

The best distribution sequence generation computational time is compared with the GSMOGA algorithm as a performance measure of the proposed algorithm. The CnnGSF algorithm generates the optimum relief distribution faster than the GSMOGA algorithm. Considering 100 generations in GSMOGA, it requires 13.49 minutes to find an optimum sequence among 100 generations of sequences. In other words, it requires 8.09 seconds to execute each iteration. In comparison, CnnGSF requires only 0.3 seconds to generate the relief items schedule. The number of iterations required to generate an optimal distribution schedule is not fixed in the GSMOGA approach. A smaller number of iterations makes the computational implementation of CnnGSF faster than GSMOGA.

**Table 7.** Simulation Results Summary

| Performance Parameters | GSMOGA Algorithm | CnnGSF Algorithm | Improvement |
| --- | --- | --- | --- |
| Total Travel Distance | 1330.965 km | 1276.607 km | 4.38% |
| Total Travel Time | 33.2741 hours | 31.915 hours | 1.3591 hours |
| Total Tours | 121 | 122 | - 1 |
| Total Transit | 18 | 8 | 10 |
| Delay Time | 18 * 30 = 9 hours | 8 * 30 = 4 hours | 44.44 % |
| Total Distribution Time | 42.2741 hours | 35.915 hours | 6.3591 hours |

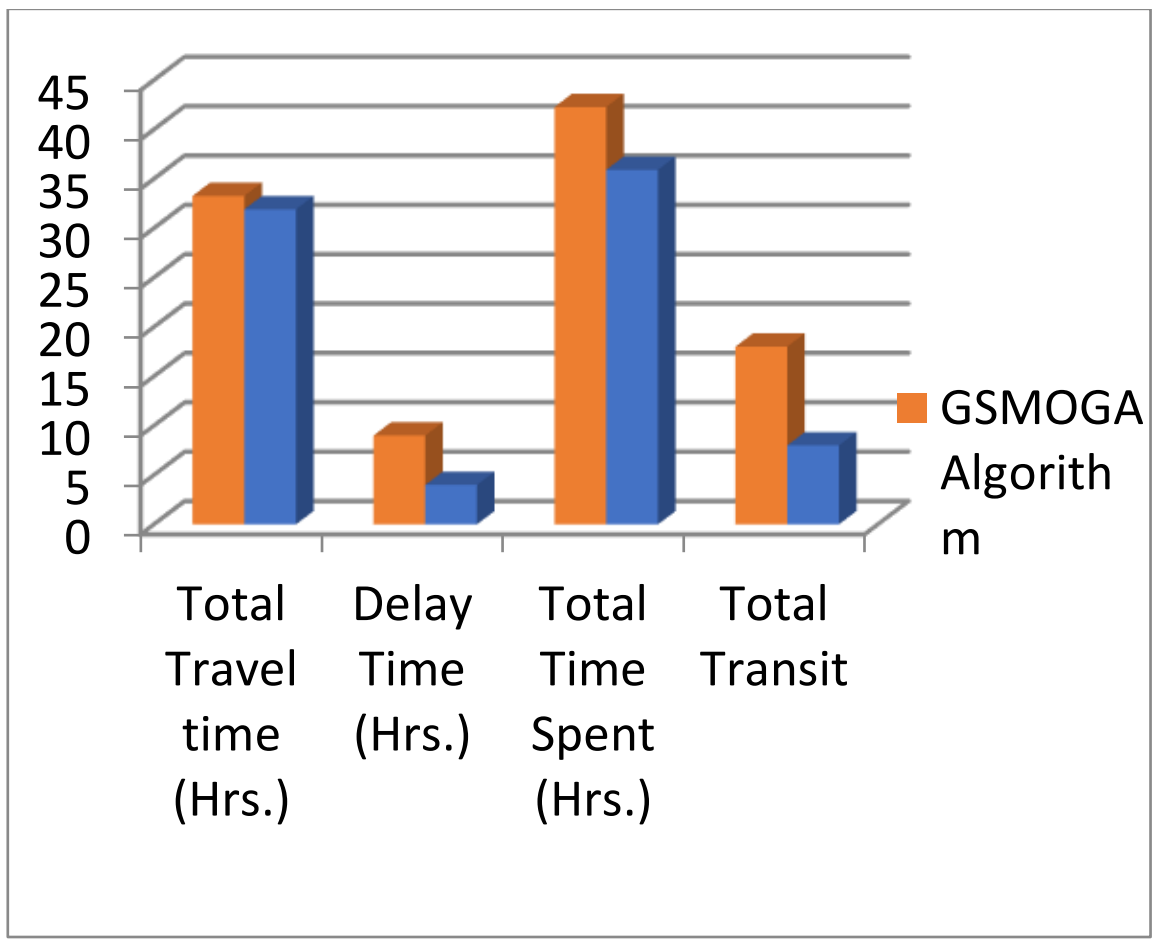

(**a**)

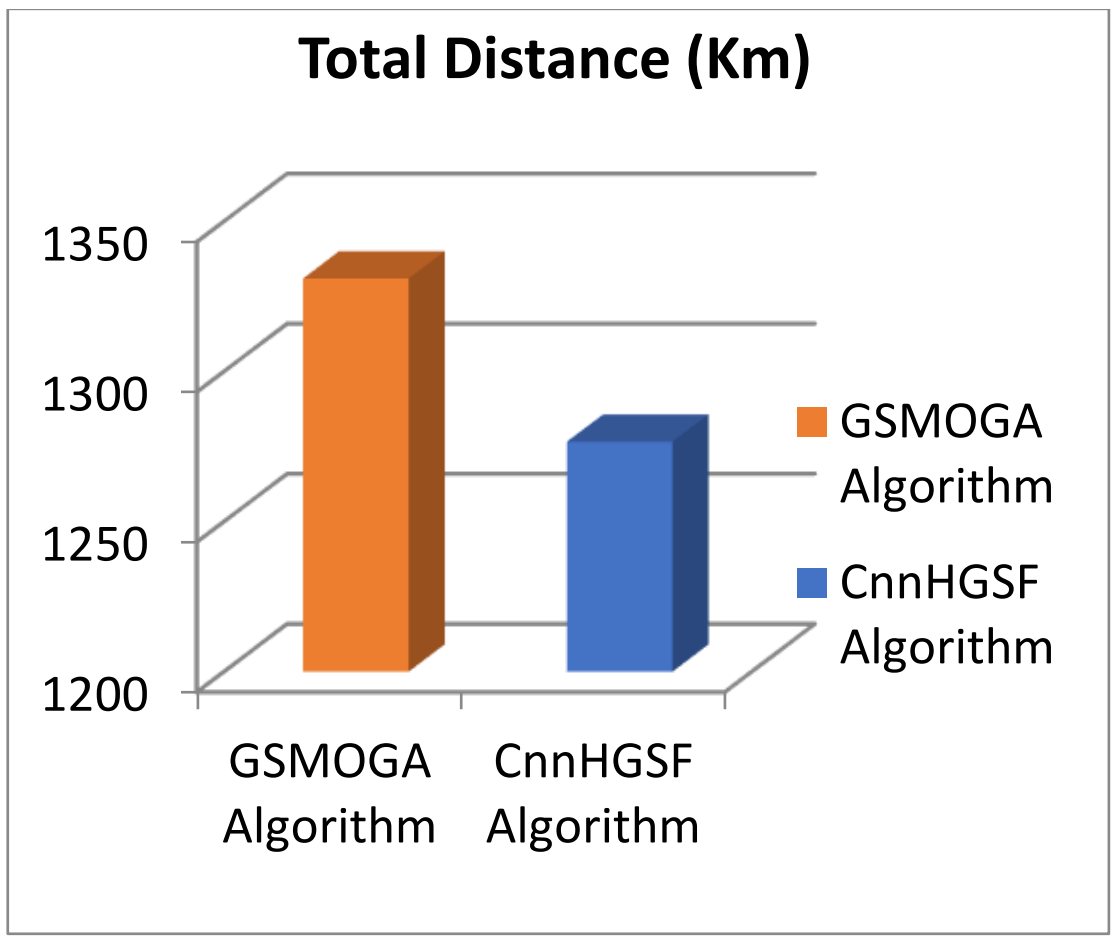

(**b**)

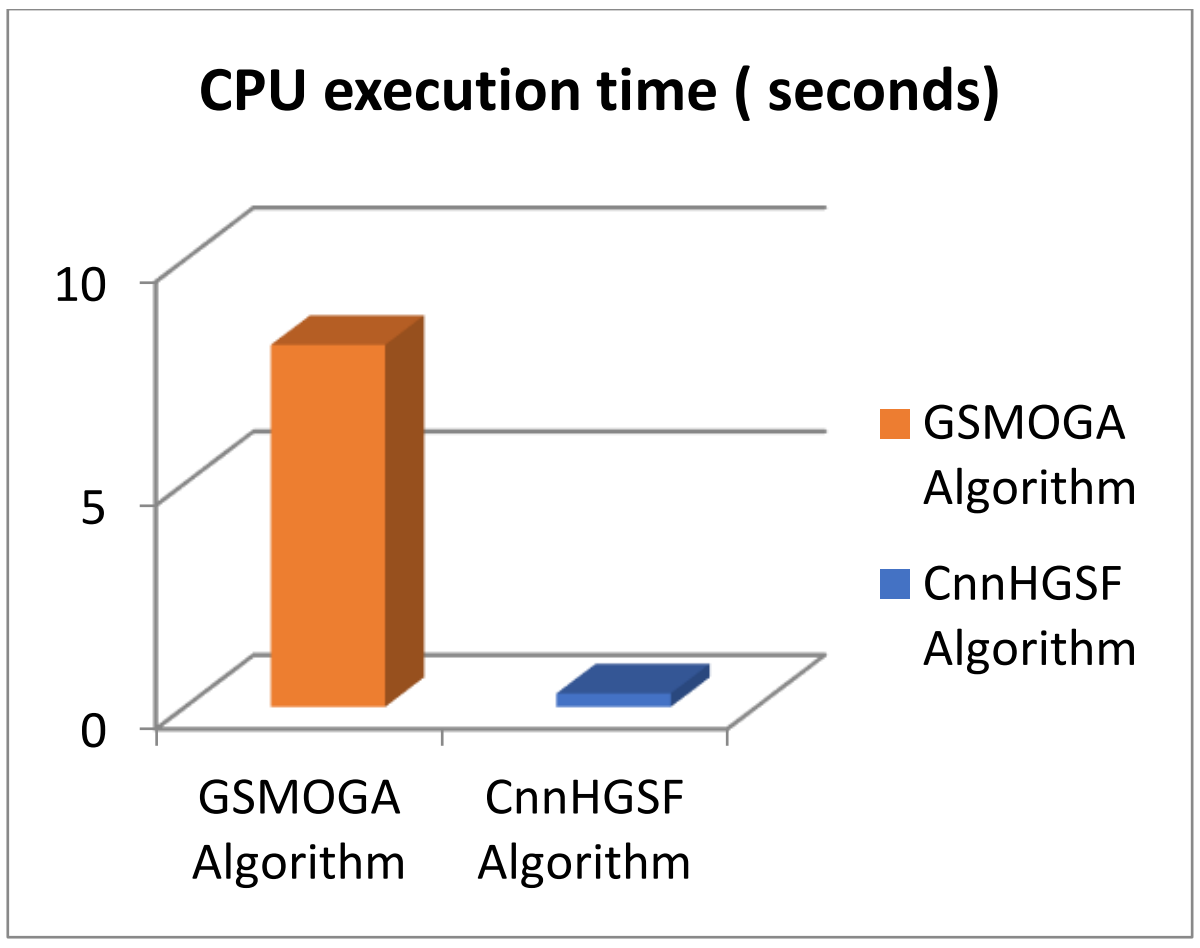

(c)

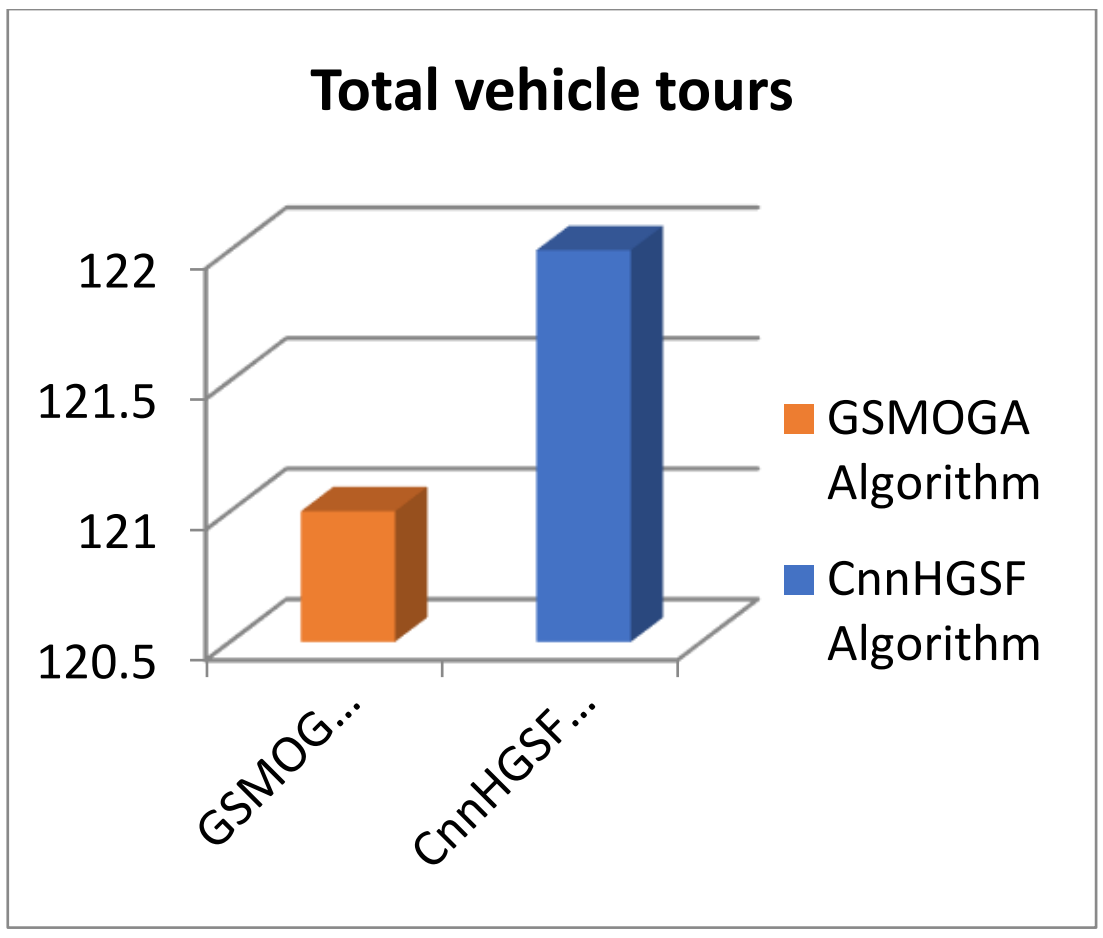

(d)

**Figure 2 (a-d).** Comparison of performance parameters between CnnGSF and GSMOGA algorithms.

The proposed CnnGSF algorithm offers an alternative way to distribute relief items in disaster scenarios. The comparative performance analysis against the GSMOGA algorithm showed that the proposed CnnGSF improved distribution time. One strength of this proposed algorithm is its feasibility checks, which offer an advantage over other heuristic algorithms used for RID tasks. The feasibility analysis guarantees the removal of redundant paths and vehicle selection in distribution schedules, which is mostly the case in many recent heuristic approaches. The algorithm avoids infeasible disaster regions and vehicles for distributing relief items by checking the appropriate demand and the volume of relief items a vehicle can distribute on a particular tour. These feasibility checks help select the best routes and disaster regions within the cluster. The CnnGSF algorithm also checks route feasibility. By doing so, the algorithm not only finds the shortest route between supply points and disaster regions but also checks feasibility in terms of route redundancy. Avoiding redundant routes selects only feasible routes for vehicle transportation. Therefore, the transportation schedule reduces overall travel distance and, hence, distribution time. Including a feasibility check reduces overall distribution time. In addition, the distribution time is calculated with the delay time (offset time) required for a vehicle to unload relief items at one disaster region before travelling to another. Including delay time in the distribution schedule reflects real-time distribution modelling. With the inclusion of delay time, the proposed CnnGSF has been shown to improve the minimisation of distribution time.

## 6. Discussion and Conclusions

This study proposes an improved alternative algorithm (CnnGSF) for distributing relief items in a disaster environment. The algorithm uses a clustering approach based on the nearest neighbour principle to group disaster regions and supply points. We also present a greedy heuristic search for partial relief distribution for vehicles with free space, dispatching to additional demand regions. As a contribution of this work in terms of the inclusion of the vehicle’s feasibility and route feasibility checks. The proposed algorithm selects only feasible schedules for partial relief distribution within the same cluster. The algorithm also considers the delay time for each vehicle with a transit node carrying partial relief items. The algorithm's performance is compared with the earlier benchmark GSMOGA algorithm. Using the same parameters as GSMOGA, the proposed CnnGSF algorithm shows improved performance over GSMOGA. CnnGSF reduced total travel distance by 4.38% and improved distribution time by 15.04%. The proposed algorithm has fewer hours of transit time in comparison to GSMOGA. This reduction in travel time and transit time plays a significant role in disaster environments for the distribution of relief items since relief support to disaster victims at the earliest possible time is desired. The proposed algorithm generates relief item distribution schedules that support decision-makers in planning distribution tasks as post-disaster relief activity.

One limitation of this work is that the proposed algorithm uses only one use-case dataset; therefore, the comparative analysis is limited to the algorithm designed for that use case. This is primarily because no exact-match scenario dataset exists among the very limited earthquake relief item distribution data available. This opens scope for further research in which the proposed algorithm can be incorporated into multiple use-case scenarios, including variations such as heterogeneous vehicle resources with multiple operational costs and capacities. Also, real-time post-disaster route conditions can be incorporated to improve route feasibility checks. In addition, setting priorities in disaster regions can improve distribution strategies more effectively.